\documentclass[letterpaper,11pt]{article}
\usepackage[T1]{fontenc}
\usepackage{lmodern}
\usepackage{amsmath,amssymb,amsthm}
\usepackage[margin=1in]{geometry}
\usepackage{enumitem}
\usepackage{booktabs}
\usepackage{tikz}
\usepackage{subcaption}
\usetikzlibrary{calc}
\usepackage[hidelinks]{hyperref}

\theoremstyle{plain}
\newtheorem{theorem}{Theorem}[section]
\newtheorem{lemma}[theorem]{Lemma}
\newtheorem{proposition}[theorem]{Proposition}
\newtheorem{corollary}[theorem]{Corollary}
\theoremstyle{remark}

\setlist[enumerate]{leftmargin=2.1em,itemsep=1pt,topsep=3pt}

\newcommand{\eps}{\varepsilon}
\newcommand{\ca}{2_a}
\newcommand{\cb}{2_b}

\title{Every $3$-irregular subcubic graph is packing $(1,2,2,3)$-colorable}\date{}

\author{
Xujun Liu\thanks{Department of Applied Mathematics, School of Mathematics and Physics, Xi'an Jiaotong-Liverpool University, Suzhou, Jiangsu Province, 215123, China, \texttt{xujun.liu@xjtlu.edu.cn}; the research of X. Liu was supported by the National Natural Science Foundation of China under grants No.~12401466 and No.~12671413, Jiangsu Young Scientific and Technological Talents Promotion Programme, and Suzhou Young Scientific and Technological Talents Promotion Programme.}
\and
Rong Luo\thanks{School of Mathematical and Data Sciences, West Virginia University, Morgantown, West Virginia, 26506, USA, \texttt{rluo@math.wvu.edu}. }
\and
Zihui Xu\thanks{School of Mathematics and Physics, Xi'an Jiaotong-Liverpool University, Suzhou, Jiangsu Province, 215123, China, \texttt{zihui.xu2503@student.xjtlu.edu.cn}.}
}

\begin{document}

\maketitle

\begin{abstract}
For a non-decreasing sequence $S=(s_1,\dots,s_k)$ of positive integers, a
packing $S$-coloring of a graph $G$ is a partition of $V(G)$ into sets
$V_1,\dots,V_k$ such that any two distinct vertices in $V_i$ are at distance at
least $s_i+1$. A subcubic graph is $3$-irregular if two vertices of degree three cannot be adjacent. Gastineau and Togni proved that every $3$-irregular
subcubic graph is packing $(1,2,2,2)$-colorable and asked in 2016 whether there is a
$3$-irregular subcubic graph that is not packing $(1,2,2,3)$-colorable. 

In this paper, we prove that every $3$-irregular subcubic graph is packing
$(1,2,2,3)$-colorable, which answers their question in the negative. Our result is the best possible, since we found $3$-irregular subcubic graphs that are not packing $(1,2,2,4)$-colorable, not packing $(1,2,3,3)$-colorable, and not $(2,2,2,3)$-colorable, respectively, as well as subcubic graphs that are not packing
$(1,2,2,3)$-colorable.
\end{abstract}

\section{Introduction}

For a positive integer $i$, a set of vertices in a graph $G$ is
\emph{$i$-independent} if any two of its distinct vertices are at distance at
least $i+1$ in $G$. For a non-decreasing sequence $S=(s_1,\dots,s_k)$ of
positive integers, a \emph{packing $S$-coloring} of $G$ is a partition of $V(G)$
into sets $V_1,\dots,V_k$ such that $V_i$ is $s_i$-independent for each $i$.
Goddard and Xu~\cite{GX12} introduced this notion to generalize the
packing colorings of Goddard et al.~\cite{GHHHR08}, for which
$S=(1,2,\ldots,k)$. See~\cite{BFKR20} for a survey.

A graph is \emph{subcubic} if its maximum degree is at most three.
Although cubic graphs have unbounded packing chromatic number~\cite{BKL18},
every subcubic graph admits a packing $(1,1,2,2,2)$-coloring~\cite{GT16}
and a packing $(1,1,2,2,3)$-coloring~\cite{LZZ25}. Hou, Liu and
Wang~\cite{HLW26} proved that $(1,1,2,2)$ suffices for every connected
subcubic graph other than the Petersen graph.

A subcubic graph is called \emph{$3$-irregular} if its vertices of degree
three form an independent set. Such graphs are also called
$0$-saturated~\cite{MT25}. Gastineau and Togni~\cite{GT16} proved that
every $3$-irregular subcubic graph admits a packing $(1,2,2,2)$-coloring.
They asked whether every such graph also admits a packing $(1,1,3)$-coloring
and whether there is one with no packing $(1,2,2,3)$-coloring.
Yang and Wu~\cite{YW23} answered the first question in the affirmative.
In this paper we answer the second question in the negative.

\begin{theorem}\label{thm:main}
Every $3$-irregular subcubic graph is packing $(1,2,2,3)$-colorable.
\end{theorem}

Our result is sharp. The cycle $C_5$ has no packing $(1,2,2)$-coloring,
since its three color classes would cover at most $2+1+1$ vertices.
Moreover, none of the sequences $(2,2,2,3)$, $(1,2,3,3)$ and $(1,2,2,4)$
suffices, as we show in Proposition~\ref{prop:sharp}.

The proof of Theorem~\ref{thm:main} is based on a coloring theorem for
signed cubic multigraphs. We first reduce the problem to graphs obtained
from a cubic multigraph by subdividing each edge once or twice. We give
the former edges negative sign and the latter positive sign. A signed
$3$-coloring of the multigraph with all signs reversed determines the
colors of the original vertices. On each edge subdivided once we use
color $1$ for the new vertex. On an edge subdivided twice we can use
color $1$ only once. The main difficulty is to choose which of the two
vertices receives the other color and to do so consistently at every
vertex of the multigraph.

Section~\ref{sec:terms} introduces the notation and the signed coloring
result used in the proof. In Section~\ref{sec:aux} we prove two auxiliary
lemmas. Section~\ref{sec:signed} establishes the decomposition that
allows us to make these choices. We prove Theorem~\ref{thm:main} and
give the sharpness examples in Section~\ref{sec:proof}.

\section{Terminology and notation}\label{sec:terms}

Graphs are finite and simple unless otherwise specified. A vertex of
degree $i$ is called an \emph{$i$-vertex}. We denote the four colors
of a packing $(1,2,2,3)$-coloring by $1,\ca,\cb,3$. The two classes
corresponding to $\ca$ and $\cb$ are each $2$-independent.

A multigraph may have parallel edges and loops. A loop contributes two
to the degree of its incident vertex. We regard a loop as a cycle of
length one and two parallel edges as a cycle of length two.
For $X\subseteq V(H)$ and $F\subseteq E(H)$, we write $H-X$ and $H-F$
for the multigraphs obtained by deleting $X$ and $F$, respectively.
We also use $F$ for the subgraph formed by its edges and their ends.

A \emph{signed multigraph} $(H,\sigma)$ is a multigraph $H$ together
with a signature $\sigma:E(H)\to\{+1,-1\}$. An edge $e$ is positive
if $\sigma(e)=+1$ and negative otherwise. We write $-H$ for $(H,-\sigma)$
when the signature is understood. A signed multigraph is \emph{balanced}
if every cycle contains an even number of negative edges. In a balanced
signed $K_4$ the negative edges form a cut, possibly empty. Indeed,
fix a vertex $w$, put $\tau(w)=1$ and let $\tau(v)=\sigma(wv)$ for
$v\ne w$. Since each triangle is balanced, $\sigma(uv)=\tau(u)\tau(v)$
for every edge $uv$.

Following~\cite{Zas82,MRS16}, a \emph{signed $3$-coloring} of $(H,\sigma)$
is a mapping $q:V(H)\to\{0,+1,-1\}$ such that
\[
 q(u)\ne \sigma(e)q(v)
\]
for each edge $e$ with ends $u$ and $v$. In particular, a negative loop
forbids zero at its vertex and a positive loop precludes such a coloring.

We use the following consequence of the signed version of Brooks' theorem.

\begin{lemma}\label{lem:brooks}
Every connected cubic signed multigraph without positive loops admits
a signed $3$-coloring unless it is a balanced signed $K_4$.
\end{lemma}

\begin{proof}
For loopless multigraphs this follows from Schweser and
Stiebitz~\cite[Corollary~2.5 and Proposition~1.6]{SS17}.
Indeed, among the exceptional graphs in their theorem only a balanced
$K_4$ is cubic. The cycles have degree two, and the graphs obtained by
doubling each edge of a complete graph or an odd cycle have even degree.

If there is a loop at $r$, color the vertices in order of nonincreasing
distance from $r$. At a vertex other than $r$ without a loop, at most
two edges lead to previously colored vertices, each forbidding just one
value. At a vertex with a loop, including $r$, there is only one other
incident edge, so one of $+1$ and $-1$ is available.
\end{proof}

\section{Auxiliary lemmas}\label{sec:aux}

A multigraph is a \emph{pseudoforest} if each component contains at most
one cycle. Equivalently, it admits an orientation with indegree at most
one at each vertex. To see this, orient each tree away from a root and
each cycle cyclically, directing the remaining edges away from the cycle.
Conversely, in such an orientation each component has at most as many
edges as vertices and hence at most one cycle. Reversing all edges gives
the same characterization in terms of outdegree.

\begin{lemma}\label{lem:simultaneous}
Let $T_+$ and $T_-$ be multigraphs on the same vertex set $R$ with
$\Delta(T_+)\le3$ and $\Delta(T_-)\le3$. Then $R$ has a partition into sets $X_+$
and $X_-$ such that $T_+[X_+]$ and $T_-[X_-]$ are pseudoforests.
\end{lemma}

\begin{proof}
Take disjoint copies of $T_+$ and $T_-$ and join the two copies
$v^+,v^-$ of each $v\in R$ by an edge $e_v$. The resulting multigraph
has maximum degree at most four. Pair its odd-degree vertices, add an
edge for each pair and orient an Euler tour of each component
as in~\cite{Die17}. After deleting the added edges each outdegree is
at most two.

Put $v$ in $X_\eps$ if $e_v$ is directed away from $v^\eps$.
Then each vertex of $T_\eps[X_\eps]$ has outdegree at most one,
as required.
\end{proof}

A \emph{star forest} is a disjoint union of stars. For a star with
one edge we specify which end is its center.

\begin{lemma}\label{lem:star}
Let $D$ be a set of nonisolated vertices of a loopless multigraph $J$.
There is a star forest in $J$ covering $D$ with all its leaves in $D$.
\end{lemma}

\begin{proof}
Choose an inclusion-minimal set $F$ of edges covering $D$.
Every edge of $F$ has an end in $D$ incident with no other edge of $F$.
Thus each component of $F$ is a star. If it has just one edge, choose
such an end as its leaf.
\end{proof}

\section{A decomposition theorem for signed cubic multigraphs}\label{sec:signed}

Let $q$ be a signed $3$-coloring of $(H,\sigma)$. Write $Z=q^{-1}(0)$
and $V_\eps=q^{-1}(\eps)$ for $\eps\in\{+1,-1\}$, abbreviating the
subscripts $+1$ and $-1$ to $+$ and $-$. The set $Z$ is independent.
The ends of a negative edge have labels $\eps,\eps$ or $\eps,0$
in some order, for a unique $\eps$. Thus the negative edges partition
naturally into two subgraphs $K_+(q)$ and $K_-(q)$, where $K_\eps(q)$
consists of the vertices in $V_\eps\cup Z$ and all negative edges
between them.

\begin{theorem}\label{thm:decomposition}
Let $(H,\sigma)$ be a cubic signed multigraph admitting a signed
$3$-coloring. Then it has a signed $3$-coloring $q$ such that, for
each $\eps\in\{+1,-1\}$, $K_\eps(q)$ contains a star forest $F_\eps$
satisfying the following conditions.
\begin{enumerate}[label=\textup{(\roman*)}]
\item Every vertex of $F_\eps$ has label $\eps$.
\item Every edge of $H$ incident with a leaf of $F_\eps$ is negative.
\item $K_\eps(q)-F_\eps$ is a pseudoforest.
\end{enumerate}
\end{theorem}

\begin{proof}
Choose a signed $3$-coloring $q$ with as few zeros as possible and
write $K_\eps=K_\eps(q)$. Let $R$ consist of the vertices outside $Z$
incident only with negative edges and having all their neighbors other
than themselves in $Z$. We may change the label of any vertex of $R$
to either sign independently of the others. We shall use this freedom
to obtain (iii).

Consider a vertex $z\in Z$. Each incident edge $e=zw$ forbids the value
$\sigma(e)q(w)$ at $z$. We claim that the edges from $z$ to vertices
outside $R$ forbid both signs. Otherwise, let $t$ be a sign they do
not forbid. Assign $t$ to all neighbors of $z$ in $R$ and then to $z$
itself. This is possible since all edges from $z$ to $R$ are negative,
contrary to the choice of $q$.

Consequently, at most one edge joins $z$ to $R$. Moreover,
$d_{K_\eps}(z)\le2$, since all edges of $K_\eps$ at $z$ forbid the
same value $-\eps$. If $z$ has a neighbor in $R$, the other two edges
forbid different values and hence $d_{K_\eps-R}(z)\le1$.

Fix $\eps$ and let $D_\eps$ consist of the vertices of $V_\eps\setminus R$
incident only with negative edges. Each vertex in $D_\eps$ has a negative
edge to another vertex of $V_\eps$, by the definition of $R$.
Apply Lemma~\ref{lem:star} to the negative non-loop edges within
$V_\eps$ to obtain a star forest $F_\eps$ covering $D_\eps$ with all
leaves in $D_\eps$. This gives (i) and (ii). No vertex of $F_\eps$
belongs to $R$, so subsequent changes of labels on $R$ preserve both
conditions.

Put $B_\eps=(K_\eps-F_\eps)-R$. Every vertex of degree three in
$K_\eps$ outside $R$ belongs to $D_\eps$ and is covered by $F_\eps$.
Thus $B_\eps$ consists of paths and cycles, where a single vertex counts
as a path. By the degree bounds at $z$ above, no edge from $R$ meets
a cycle of $B_\eps$, and at most two such edges meet any path, one at
each end.

Construct a multigraph $T_\eps$ on $R$ by retaining all loops of $H$
at vertices of $R$ and adding an edge $rs$ whenever two edges from
$r,s\in R$ meet the ends of the same path of $B_\eps$. This edge is
a loop if $r=s$. Each edge from $R$ to $Z$ is used at most once in
this construction, so $\Delta(T_\eps)\le3$.

By Lemma~\ref{lem:simultaneous}, we can partition $R$ into $X_+$ and
$X_-$ so that both $T_+[X_+]$ and $T_-[X_-]$ are pseudoforests.
Give each vertex of $X_\eps$ label $\eps$ and denote the resulting
coloring by $q'$.

To verify (iii), consider $K_\eps(q')-F_\eps$. Its components meeting
$X_\eps$ are obtained from $T_\eps[X_\eps]$ by replacing each added edge
by the path it represents, including the two edges to $R$, and attaching
the paths of $B_\eps$ joined to $X_\eps$ by just one edge. Neither
operation creates an additional cycle. All remaining components are
paths or cycles of $B_\eps$. Hence $K_\eps(q')-F_\eps$ is a pseudoforest.
\end{proof}

\section{Proof of Theorem~\ref{thm:main}}\label{sec:proof}

\begin{proof}[Proof of Theorem~\ref{thm:main}]
Suppose the theorem is false. Among connected counterexamples $G$ choose
one minimizing the number of leaves plus the number of $2$-vertices
having no $3$-neighbor. This is possible since components can be colored
independently.

We first show that $G$ has minimum degree two and no $2$-vertex is
adjacent to two $2$-vertices. If $v$ is a leaf, join $v$ to a vertex
of a new triangle by an edge. If $v$ is a $2$-vertex with no $3$-neighbor,
join $v$ to a vertex of a new triangle by a path of length two with a
new internal vertex. In either case the resulting graph is $3$-irregular
and subcubic. It is still a counterexample since a packing coloring
restricts to every subgraph. The vertex $v$ is no longer counted and
no vertex takes its place, contrary to our choice of $G$.

Suppressing all $2$-vertices of $G$ gives a connected cubic multigraph
$H$. Each edge $e$ of $H$ corresponds to a path $P_e$ in $G$ with one
or two internal vertices, since the $3$-vertices are independent and
the $2$-vertices induce a matching and isolated vertices. We call $P_e$
a \emph{thread} and give $e$ negative sign if $P_e=uxv$ and positive
sign if $P_e=uxyv$. In the latter case $u=v$ is allowed and $P_e$
is a triangle. Thus every loop of $H$ is positive.

We call the vertices of $H$ branch vertices of $G$. Two distinct branch
vertices at distance two must receive different colors if both are
colored from $\{\ca,\cb,3\}$. This is why we use a signed $3$-coloring
of $-H$, in which the edges corresponding to short threads are positive.

\medskip\noindent
\textbf{Case 1.} \emph{$-H$ is not a balanced signed $K_4$.}

By Lemma~\ref{lem:brooks} and Theorem~\ref{thm:decomposition}, $-H$
has a signed $3$-coloring $q$ and star forests $F_+,F_-$ satisfying
\textup{(i)}--\textup{(iii)}. Put $W_\eps=K_\eps(q)-F_\eps$.
Orient each star away from its center and each pseudoforest $W_\eps$
so that every vertex has indegree at most one. This orients exactly
the edges corresponding to long threads.

Define $\phi(+1)=\ca$, $\phi(-1)=\cb$ and $\phi(0)=3$.
Give each branch vertex $v$ color $c(v)=\phi(q(v))$ and each internal
vertex of a short thread color $1$. For each remaining edge $e$
directed from $u$ to $v$, write $P_e=uxyv$ and put
\[
 c(x)=1,\qquad
 c(y)=\begin{cases}
 3 & \text{if $e\in F_\eps$},\\
 \phi(-\eps) & \text{if $e\in E(W_\eps)$}.
 \end{cases}
\]

Each thread contains exactly one vertex of color $1$, so these vertices
are independent. The distance requirements hold among branch vertices
since the ends of a short thread have different labels, $q^{-1}(0)$ is independent
in $H$, and any path through two or more threads has length at least four.

If $y$ has color $\phi(-\eps)$, the labels of $u$ and $v$ belong to
$\{0,\eps\}$, and every other branch vertex is at distance at least
three from $y$. Two internal vertices of color $\phi(-\eps)$ at distance
two would correspond to two edges of $W_\eps$ directed into the same vertex.

If $y$ has color $3$, then $u$ and $v$ both have label $\eps$ by (i).
Every other branch vertex is at distance at least four from $y$, since
$y$ is two steps from the center $u$ and every thread at the leaf $v$
is long by (ii). Two distinct star edges can meet only at their common
center, which is two steps from each of the corresponding vertices of
color $3$. If the edges are disjoint, a path between these vertices
passes through at least two distinct branch vertices and again has
length at least four.

\medskip\noindent
\textbf{Case 2.} \emph{$-H$ is a balanced signed $K_4$.}

The long threads correspond to a cut of $K_4$. If the cut is empty,
color all branch vertices with $1$ and use $\ca,\cb,3$ on the internal
vertices of the three perfect matchings, one color per matching.
Internal vertices corresponding to disjoint edges are at distance four.

Otherwise color the internal vertices of the short threads with $1$.
We list the colors along each long thread in the indicated order.
If the cut is a star with center $x$ and leaves $u,v,w$, use
\[
 xu:(\ca,\cb,1,\ca),\qquad xv:(\ca,3,1,\cb),\qquad
 xw:(\ca,1,\cb,3).
\]
If the cut is a $4$-cycle with parts $\{x,y\}$ and $\{u,v\}$, use
\[
\begin{array}{ll}
 xu:(\ca,1,\cb,\ca), & yv:(\cb,1,\ca,\cb),\\
 xv:(\ca,1,3,\cb), & yu:(\cb,1,3,\ca).
\end{array}
\]
In both displays, repeated branch colors occur only across long threads.
Each internal $\ca$ or $\cb$ differs from both end colors, and no two
with the same color share a neighbor. The two vertices of color $3$
are four steps apart, via $x$ and the thread $xw$ in the star case,
and via the short thread $uv$ in the cycle case. Thus every case gives
a packing $(1,2,2,3)$-coloring of $G$, a contradiction.
\end{proof}

The same conclusion holds for infinite graphs.

\begin{corollary}\label{cor:infinite}
Every $3$-irregular subcubic graph, finite or infinite, admits a packing
$(1,2,2,3)$-coloring.
\end{corollary}

\begin{proof}
It suffices to consider a connected infinite graph $G$. Fix a vertex
$v$ and let $B_n$ be the ball of radius $n$ about $v$. Each $G[B_n]$
is finite, subcubic and $3$-irregular, so it admits a packing
$(1,2,2,3)$-coloring. By successively passing to infinite subsequences
we may choose a diagonal subsequence of these colorings that eventually
agrees on each $B_k$. The resulting coloring of $G$ is valid since any
path witnessing a violation lies in some $B_k$.
\end{proof}

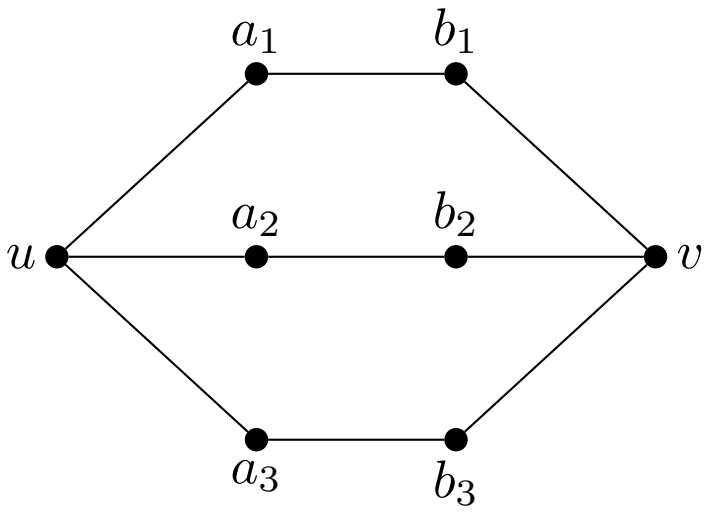
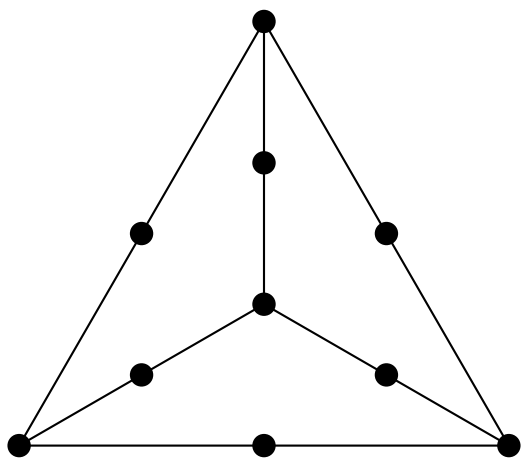
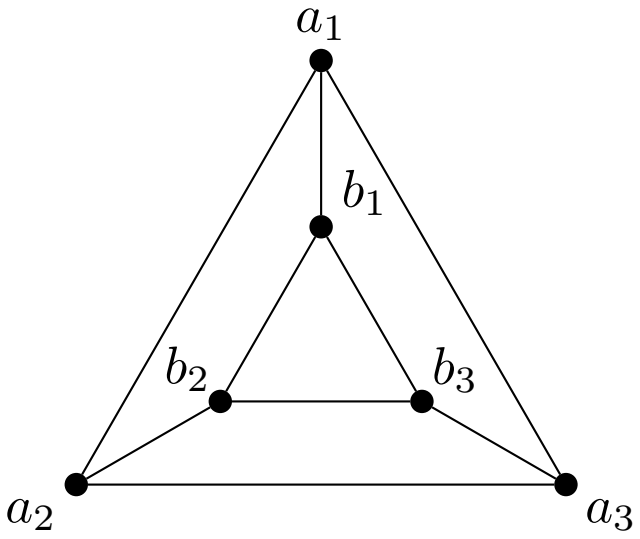
\begin{figure}[ht]
\centering
\tikzset{
  vtx/.style={circle,fill=black,draw=black,inner sep=0pt,minimum size=4pt},
  edg/.style={black,thin},
  every label/.append style={font=\small,inner sep=1.5pt}}
\begin{subfigure}[t]{0.31\textwidth}
\centering
\begin{tikzpicture}[scale=1.1]
\node[vtx,label=left:$u$]   (u)  at (-1.8,0)    {};
\node[vtx,label=right:$v$]  (v)  at (1.8,0)     {};
\node[vtx,label=above:$a_1$] (a1) at (-0.6,1.1)  {};
\node[vtx,label=above:$b_1$] (b1) at (0.6,1.1)   {};
\node[vtx,label=above:$a_2$] (a2) at (-0.6,0)    {};
\node[vtx,label=above:$b_2$] (b2) at (0.6,0)     {};
\node[vtx,label=below:$a_3$] (a3) at (-0.6,-1.1) {};
\node[vtx,label=below:$b_3$] (b3) at (0.6,-1.1)  {};
\foreach \i in {1,2,3} \draw[edg] (u)--(a\i)--(b\i)--(v);
\end{tikzpicture}
\caption{$\theta(3,3,3)$.}
\label{fig:theta333}
\end{subfigure}
\hfill
\begin{subfigure}[t]{0.31\textwidth}
\centering
\begin{tikzpicture}[scale=1.1]
\coordinate (x) at (0,0);
\coordinate (p1) at (90:1.7);
\coordinate (p2) at (210:1.7);
\coordinate (p3) at (330:1.7);
\draw[edg] (x)--(p1) (x)--(p2) (x)--(p3) (p1)--(p2)--(p3)--(p1);
\foreach \c in {x,p1,p2,p3} \node[vtx] at (\c) {};
\foreach \s/\t in {x/p1,x/p2,x/p3,p1/p2,p2/p3,p3/p1}
  \node[vtx] at ($(\s)!1/2!(\t)$) {};
\end{tikzpicture}
\caption{$S(K_4)$.}
\label{fig:SK4}
\end{subfigure}
\hfill
\begin{subfigure}[t]{0.31\textwidth}
\centering
\begin{tikzpicture}[scale=1.1]
\node[vtx,label=90:$a_1$]  (a1) at (90:1.7)  {};
\node[vtx,label=210:$a_2$] (a2) at (210:1.7) {};
\node[vtx,label=330:$a_3$] (a3) at (330:1.7) {};
\node[vtx,label=15:$b_1$]  (b1) at (90:0.7)  {};
\node[vtx,label={[label distance=-2pt]105:$b_2$}] (b2) at (210:0.7) {};
\node[vtx,label={[label distance=-2pt]25:$b_3$}] (b3) at (330:0.7) {};
\draw[edg] (a1)--(a2)--(a3)--(a1) (b1)--(b2)--(b3)--(b1);
\foreach \i in {1,2,3} \draw[edg] (a\i)--(b\i);
\end{tikzpicture}
\caption{The triangular prism.}
\label{fig:prism}
\end{subfigure}
\caption{The examples in Proposition~\ref{prop:sharp}.}
\label{fig:counterexamples}
\end{figure}

We conclude with the three examples in Figure~\ref{fig:counterexamples}, which show the sharpness of our result.

\begin{proposition}\label{prop:sharp}\leavevmode
\begin{enumerate}[label=\textup{(\roman*)}]
\item\label{sharp:theta} $\theta(3,3,3)$ has no packing $S$-coloring for $S=(1,2,3,3)$ or $(2,2,2,3)$.
\item\label{sharp:K4} $S(K_4)$ is not packing $(1,2,2,4)$-colorable.
\item\label{sharp:prism} The triangular prism $K_3\,\square\,K_2$ is not packing $(1,2,2,3)$-colorable.
\end{enumerate}
\end{proposition}

\begin{proof}
\ref{sharp:theta} Write the three paths as $ua_ib_iv$, $1\le i\le3$. We observe $\theta(3,3,3)$ is a bipartite graph with two parts $X=\{u,b_1, b_2, b_3\}$ and $Y=\{a_1,a_2,a_3,v\}$. The graph has diameter three, and any two vertices in the same
bipartition class are at distance two. Thus a $3$-independent set
has at most one vertex and a $2$-independent set has at most two.
A packing $(2,2,2,3)$-coloring would cover at most seven vertices. This is a contradiction with $|V(\theta(3,3,3))|=8$. See Figure~\ref{fig:theta333}.

A packing $(1,2,3,3)$-coloring would require at least four
vertices of color $1$. An independent set avoiding $u$ and $v$ has
size at most three, and one containing both has size two. Hence the
vertices of color $1$ is either $X$ or $Y$. The other
class needs four distinct colors but only three remain, a contradiction.

\ref{sharp:K4} In $S(K_4)$ the four original vertices (vertices in $K_4$ before subdivision) are pairwise at
distance two, so in a packing $(1,2,2,4)$-coloring at least one must
have color $1$. If $k$ of them have color $1$, the number of vertices
of this color is at most $k+\binom{4-k}{2}\le4$.
A $2$-independent set contains at most two vertices. Otherwise, it has at least three vertices, and two of them must be subdivision vertices. However, the third vertex can neither be an original vertex nor a subdivision vertex.  Finally, $S(K_4)$ has diameter four. The four classes
cover at most $9$ of its $10$ vertices, a contradiction. See Figure~\ref{fig:SK4}.

\ref{sharp:prism}
Let $a_1a_2a_3$ and $b_1b_2b_3$ be the two disjoint triangles of the triangular prism, and $a_ib_i$ is an
edge for each $1\le i\le 3$.

Note that the triangular prism has diameter two. Two vertices
in the same triangle are adjacent, $a_i$ is adjacent to $b_i$, and for
$i\ne j$ the vertices $a_i$ and $b_j$ are joined by the path $a_ia_jb_j$.
Hence a $2$-independent set has at most one vertex. An independent set
meets each triangle at most once, so it has at most two vertices.
Thus the four classes cover at most $5$ of its $6$ vertices. See Figure~\ref{fig:prism}.
\end{proof}

\noindent\textbf{Declaration of use of AI:}
The authors used ChatGPT 6 Astra to assist in preparing an initial draft. The authors subsequently
revised the manuscript and take full responsibility for its final content.

\end{document}